%% file: disposition.tex
\documentclass[12pt]{article}
\usepackage{fullpage,graphicx,psfrag,amsmath,amsfonts,verbatim,placeins}
\usepackage{algorithm,algpseudocode}
\usepackage[small,bf]{caption}
\usepackage{amssymb}
\graphicspath{{figures/}}
\usepackage{listings}
\usepackage{longtable}
\usepackage{subcaption}

\usepackage{color}

\definecolor{codegreen}{rgb}{0,0.6,0}
\definecolor{codegray}{rgb}{0.5,0.5,0.5}
\definecolor{codepurple}{rgb}{0.58,0,0.82}
\definecolor{backcolour}{rgb}{0.95,0.95,0.98}

\lstdefinestyle{mystyle}{
backgroundcolor=\color{backcolour},
keywordstyle=\color{magenta},
numberstyle=\tiny\color{codegray},
stringstyle=\color{codepurple},
basicstyle=\ttfamily\footnotesize,
breakatwhitespace=false,
breaklines=true,
captionpos=t,
keepspaces=true,
numbers=left,
numbersep=5pt,
showspaces=false,
showstringspaces=false,
showtabs=false,
tabsize=2,
}

\definecolor{seagreen}{rgb}{0.18, 0.55, 0.34}
\definecolor{mediumviolet-red}{rgb}{0.78, 0.08, 0.52}
\definecolor{violet}{rgb}{0.4, 0.0, 0.8}
\definecolor{khaki}{rgb}{0.94, 0.9, 0.55}

\lstdefinelanguage{mypython}
{
keywords=[1]{from, import, as, assert, not, print, nonneg, PSD, axis, lambda},
keywordstyle=[1]{\color{mediumviolet-red}},
keywords=[2]{cp, cpg, lo, pl, cvxpy, cvxpygen, Variable, Parameter,
CallbackParam, sqrt, numpy, np, Problem, Minimize, Maximize, value, dual_value,
solve, inner, sum, multiply, arange, range, norm1, norm2, norm_inf, abs, square,
diagonal, outer, pos, hstack, power, generate_code},
keywordstyle=[2]{\color{violet}},
upquote=true,
showstringspaces=false,
basicstyle=\ttfamily\small,
columns=fullflexible,
keepspaces=true,
emph={True,False,def,return,float,class,match,switch,len, for, while, if, in,
range, break}, emphstyle={\color{mediumviolet-red}},
belowskip=1em,
aboveskip=1em,
morecomment=[l]{\#}
}

\input{defs}

\graphicspath{{img/}}

\usepackage{mathtools}
\usepackage{adjustbox}
\usepackage{booktabs}
\usepackage{csquotes}

\usepackage{hyperref}
\hypersetup{ colorlinks   = true,    
urlcolor     = blue,    
linkcolor    = black,    
citecolor    = blue      
}

\title{Tax-Aware Asset Disposition Policy\\ via Convex Optimization}
\author{Maximilian Schaller \and Daniel Cederberg \and Stephen Boyd}

\begin{document}
\maketitle

\begin{abstract}
We consider the setting in which an individual periodically receives grants of a
single stock, which she wishes to sell over some time horizon. Holding stock
exposes the individual to risk from price variation, while selling from the
previous batches of granted stock incurs a capital gain tax, which is reduced
after the stock has been held for one year. We seek a control policy that in
each period chooses amounts of stock to sell from each of the previous grants,
taking into account taxes and risk. The goal is to maximize the risk-adjusted
excess proceeds, \ie, the net present value of the proceeds from the sales, 
net of capital gain taxes, in excess of what immediate liquidation of each 
grant would yield.

While tax-aware portfolio construction and trading is in general a nonconvex
problem, we show that this tax-aware disposition problem is convex, given future
prices.  When future prices are modeled by standard stochastic models such as a
geometric Brownian motion, the (open-loop) disposition planning problem is a
stochastic convex optimization problem, similar to simpler portfolio
construction problems. Based on this we propose a model predictive control
policy, which solves a convex quadratic program in each period to determine the
sales to make in the current period.

We demonstrate the method via simulations with synthetic and real data. All data
and open-source code required to reproduce the results of this paper are
available.
\end{abstract}

\clearpage
\tableofcontents
\clearpage

\section{Introduction}
\label{sec:intro}

\subsection{The problem}
\paragraph{Disposition.}
We consider the setting in which an individual periodically receives grants of a
single stock, which the individual wants to dispose of (sell) over some fixed
time horizon. Holding the stock gives the individual a return, but also exposes
her to risk from price variation. Selling previously granted stock incurs a
capital gain tax liability, which can be negative (for a loss) or positive (for
a gain), at either a short-term or long-term rate.  The long-term rate, which is
used when the stock has been held for more than one year, is smaller than the
short-term rate, creating an incentive to hold stock that has appreciated in
value for at least one year. In
addition there are constraints imposed by regulation, which specify time
periods when the stock cannot be sold, for example in the weeks before an
earnings announcement.
A more complex constraint, imposed to avoid wash sales (in which the IRS
disallows a capital loss),
limits the lots from which we can sell in periods in which new stock is granted.

\paragraph{Simple strategies.}
One basic disposition strategy is \emph{immediate liquidation},
where the stock is sold when it is granted.
This incurs no tax liability and no risk, but misses out on the return
of the stock.
Another simple strategy, \emph{hold}, is to not sell at all until 
the end of the horizon.
This captures the return of the stock, but also much risk, and would 
incur most of the capital gain tax at the lower long-term rate.
A simple intermediate strategy, \emph{sell when long term},
is to hold each lot of granted stock for one year, and then sell it.
Yet another intermediate strategy, \emph{sell when long term or a loss},
sells stock when it is either long term,
or would generate a capital loss.
These simple methods are readily modified when there are constraints on selling
in some periods, for example by selling the first time it is allowed, instead of 
immediately.
Which of these simple methods is best depends on the return and volatility of the 
stock price, the individual's risk preference, and the discount factor
used to derive a net present value from future income or liabilities.

\paragraph{Stochastic control problem formulation.}
We formulate the disposition problem as a stochastic control problem.   In each period
a disposition policy chooses how much from each previously and currently granted lot
is to be sold, respecting any constraints that are imposed.
When this choice is made the current asset price is known, 
but future prices are not.
We follow the traditional model of prices evolving as a geometric Brownian
motion~\cite{shreve1991brownian}.
The objective is also a traditional one, the risk-adjusted excess proceeds,
\ie, the discounted net present value of after-tax proceeds from the sales 
in excess of those of immediate liquidation.

\paragraph{Convexity.}
While portfolio construction that takes into account capital gain taxes is in
general a nonconvex problem \cite{Demiguel2005, Moehle2021}, we show that the
disposition problem is in fact convex. Somewhat surprisingly, we show that
unknown future stock prices enter the excess proceeds linearly. This makes it
straightforward to evaluate the mean and variance of the excess proceeds when
the prices are modeled as a geometric Brownian motion.

\paragraph{Model predictive control.}
We propose a model predictive control (MPC) policy that in each period solves a
convex optimization problem to plan stock sales over the remaining periods,
using forecasts of unknown future quantities such as limits on sales and grants.  
To handle risk, \ie, price uncertainty, we use a traditional mean--variance
approach, maximizing the mean minus a positive multiple of the variance of the
excess proceeds.

\paragraph{Results.}
Numerical simulations show that the MPC policy combines the four simple strategies
in an adaptive way, delivering better performance than any of them.
We demonstrate the method on synthetic and real data.
All data and code needed to reproduce the results of this paper are 
available at
\begin{center}
\url{https://github.com/cvxgrp/disposition-policy}.
\end{center}

\subsection{Related work}
Early work on trading with taxes on capital gains considers a single stock, held
as a single lot, and finds the optimal trading policy analytically or by dynamic
programming. The stock can be sold and immediately repurchased at no cost to
realize a tax benefit, and is eventually sold at a time beyond the investor's
control, such as her death. With a single tax rate on realized gains and losses,
the after-tax proceeds at this final sale are maximized by realizing every loss
as soon as it occurs and immediately repurchasing the stock (which resets the
basis), and deferring every gain until the final sale \cite{Constantinides1983}.
With different short- and long-term rates, it is optimal to realize losses while
they are short term, and it can be optimal to realize a long-term gain and
repurchase the stock, so that future losses are again short term
\cite{Constantinides1984}. With trading within the year rather than once a year,
long-term gains and losses are realized only when the ratio of the price to the
cost basis is below a threshold \cite{Dammon1996}. These results are for one
share with one cost basis; when the shares held have many different bases, the
state must track every basis, and dynamic programming becomes intractable. This
is avoided in \cite{Dammon2001} by modeling the cost basis of all shares as
their average purchase price.

Another approach to trading with capital gain taxes, which handles multiple
lots directly, is to optimize directly over the trades. With prices given by a
binomial tree model, the multi-period problem is convex when wash sales are
allowed, but the number of variables grows exponentially with the horizon
\cite{Demiguel2005}. Rather than solving it exactly, \cite{Haugh2016} proposes
simple heuristic trading policies for many lots with distinct short- and
long-term rates, and bounds their suboptimality.

When wash sales are not allowed, the problem is nonconvex, even in a single
period \cite{Demiguel2005, Moehle2021}. A convex relaxation for the single
period problem is given in \cite{Moehle2021}. In the disposition problem,
however, the investor only sells lots she has been granted, so the tax liability
is linear in the sales, and the wash sale rule is a linear constraint. We
observe that future prices then enter the proceeds linearly as well, so the mean
and variance of the proceeds are available in closed form, and planning sales
over the whole horizon under uncertain prices is a convex stochastic
optimization problem. Similar multi-period portfolio problems without taxes are
regularly handled by model predictive control, based on solving a convex
planning problem in each period as forecasts are updated \cite{Boyd2017}.

\subsection{Outline}
In \S\ref{s-disposition} we set our notation and describe the details of
the stock sales and the associated capital gain taxes, and define the excess
proceeds of a disposition plan.
In \S\ref{s-tax-aware-policy} we formulate the stochastic control problem, taking
into account when decisions are made, and what information is available when
they are made. In \S\ref{s-mpc} we describe our proposed MPC policy, and in
\S\ref{s-experiments} we describe numerical experiments.
We conclude in \S\ref{s-conclusions}.

\section{Disposition}\label{s-disposition} 
In this section we describe the process of acquisition and disposition of the
asset over some time horizon.

\subsection{Proceeds}
We consider a horizon of $T$ months, from $t=1$ to $t=T$, over which an asset is
acquired and sold. For time period $t$, we let $g_t \geq 0$ denote the number of
shares granted (acquired), $s_t \geq 0$ the number of shares sold (disposed),
and $p_t > 0$ the asset price.  We assume that all granted assets are sold by
the end of the horizon, so $\ones^T g = \ones^T s$. We model the acquisition of
shares as beyond our control; but we do control the selling of shares.
The acquisition creates a tax liability, usually on the value granted, which is treated as
ordinary income.  But since this is out of our control, we do not model it.

\paragraph{Sales limits.}
We impose an upper limit on the sales, as $s \leq c$, where
$c \in \reals^T_+$ is a given limit. A common special case is
$c_t=0$, which means we cannot sell any shares in period $t$. These
limits can come from regulations; for example, shares acquired in an initial
public offering typically cannot be sold during a lock-up period, and company
employees cannot sell in the weeks before an earnings announcement. 

\paragraph{Proceeds.}
The gross proceeds of the sales in period $t$ are $s_tp_t$. We discount these
with discount factor $\delta \in (0,1]$ to get the discounted net present sales
proceeds
\[
P = \sum_{t=1}^T \delta^{t-1} s_t p_t.
\]
The proceeds $P$ is a linear function of $p$, and also of $s$.
The discount factor $\delta$ is computed from the (given) cost of capital for the individual.

\subsection{Capital gain taxes}

\paragraph{Tax lots.}
The shares granted in period $t$ form a new tax lot, with quantity $g_t$ and
cost basis $p_t$, the price against which the gain or loss is measured when the
shares are later sold. Shares sold in period $t$ must come from the current and
previous lots. We describe this by the $T \times T$ matrix $S$, with $S_{t \tau}
\geq 0$ the number of shares from the lot granted in period $\tau$ that are sold
in period $t$. We cannot sell shares that are granted in the future, so $S_{t
\tau}=0$ for $\tau > t$, \ie, $S$ is lower triangular. The row sums of $S$ give
the number of shares sold in each period, \ie, $s = S\ones$. The column sums of
$S$ give the total number of shares sold from each lot. Since every lot is fully
sold by the end of the horizon, these equal the lot sizes, \ie, $S^T \ones = g$.
In the terminology of optimal transport \cite{Gabriel2019}, we can think of 
$S$ as a transport plan from the grant schedule $g$ to the sale schedule $s$,
constrained by causality.

\paragraph{Tax liability.}
The sales in period $t$ generate a capital gain tax liability $l_t$. Consider
the $S_{t \tau}$ shares that were acquired in period $\tau$ and sold in period
$t$. The capital gain is $S_{t \tau} (p_t - p_\tau)$. When the gain is negative,
it is a loss. This gain (or loss) is taxed at either the short-term capital
gain tax rate $\rho^\text{st}$ or the long-term capital gain tax rate
$\rho^\text{lt}$, where $\rho^\text{st} > \rho^\text{lt}$ are given, depending
on whether the shares were held for less than one year or for at least one year,
\ie, whether $t-\tau<12$ or $t-\tau \geq 12$.
(The long-term rate requires a holding period of more than one year; we assume
that a sale in the twelfth month after acquisition is scheduled at least one day
after the anniversary, so that it qualifies.) We express this tax rate as
$\rho(t-\tau)$, where
\[
\rho(x) = 
\left\{
\begin{array}{ll}
\rho^\text{st}  & x<12,\\
\rho^\text{lt}  & x\geq 12.
\end{array}
\right.
\]
Summing the tax liabilities for the lots sold in period $t$, we obtain
\[
l_t = \sum_{\tau=1}^t \rho(t-\tau) S_{t \tau} (p_t- p_\tau).
\]
This tax is generally paid (or credited, if negative) in the following year, but
for simplicity we will recognize capital gain
tax liabilities when they are incurred.
Capital gains and losses are also netted each year, across all of the
individual's assets, first within the short-term and long-term categories and
then across them, and a net loss is only partially deductible. We make the
simplifying assumption that a loss reduces the tax liability at the rate of
its own category, as in the formula above. This is exact when the individual
has net short-term and long-term gains in each year.

The discounted net present total tax liability over the full horizon is then
\[
L = \sum_{t=1}^T \delta^{t-1} l_t.
\]
This expression is linear in $S$ and also linear in $p$.

\paragraph{Wash sale rule.}
The \emph{wash sale rule} disallows a capital loss on a sale if the same asset
is acquired within 30 days before or after the sale. Since we trade monthly (and
by adjusting the sales dates slightly when needed) we do not need to worry about
the wash sale rule from one period to another. However, when $g_t >0$, \ie, we
acquire the asset in period $t$, we would trigger a wash sale if we sell any
lots in period $t$ with a loss. To avoid this, we add a wash sale constraint: in
periods when we acquire the asset we do not sell lots that are at a loss, \ie, 
\[
S_{t \tau} = 0 ~\mbox{when}~ g_t>0 ~\mbox{and}~p_t < p_\tau.
\]
Lots at a gain, \ie, with $p_t \geq p_\tau$, can still be sold in such periods.
We write this constraint as
\[
S_{t \tau} = 0, \quad (t,\tau) \in \mathcal W,
\]
where $\mathcal W$ is the set of index pairs for which $g_t>0$ and $p_t<p_\tau$.


\paragraph{Feasibility.} We collect the constraints on $s$ and $S$ as
\begin{align*}
& 0 \leq s \leq c, \quad S\ones = s, \quad S^T\ones = g,\\
&S \geq 0, \quad S ~\mbox{lower triangular}, \quad
S_{t \tau} = 0 ~\mbox{for}~(t,\tau) \in \mathcal W,
\end{align*}
while considering the data $p$ and $g$ as given. These can be mutually
infeasible, \ie, there is no $S$ and $s$ that satisfy all the constraints. We
will assume, however, that there are enough periods when no asset is granted and
the limit on selling is high enough that they are mutually feasible.  This can be
guaranteed, for example, if there is at least one period after the last asset
grant in which $s_t$ is not limited.

\subsection{Excess proceeds}
\paragraph{Immediate liquidation benchmark.}
The discounted value of the grants, at the prices on the dates they are
received, is
\[
V = \sum_{t=1}^T \delta^{t-1} g_t p_t.
\]
These are the discounted proceeds of selling each grant in the period it is
received, since such sales do not incur capital gain tax (because the basis price
equals the current price).
We refer to this policy as \emph{immediate liquidation};
it corresponds to the lot sale choices $S = \diag(g)$,
the diagonal matrix with entries $g_t$. 
This is a benchmark, and need not be possible to attain when there are sales limits.

Subtracting $V$ from the discounted
post-tax proceeds $P - L$, we obtain the discounted \emph{excess proceeds} (EP),
\[
E(S) = P - L - V.
\]
For the benchmark immediate liquidation policy we have 
$P = V$ and $L = 0$, so $E(S) = 0$. Any other policy
defers some sales.  If $E(S) > 0$, the deferral beats immediate liquidation in
discounted after-tax terms, and if $E(S) < 0$, it falls short of it.
The excess proceeds $E(S)$ is an affine function of $S$ and a linear function of
$p$. This is the quantity we wish to maximize through our choice of $S$.

\section{Tax-aware disposition policy}\label{s-tax-aware-policy}

The previous section describes the accounting that leads to the excess
proceeds of a disposition plan. This quantity, which we want to maximize,
depends on all prices and granted shares, not all of which are known when the
sales must be chosen. In this section we consider the control problem, which
takes into account when information is available, and when the choice of lots to
sell must be made.

In period $t$ we must choose how much to sell from each current and previous
lot, without knowing future prices or future grants or sales limits. We choose
$S_{t \tau}$, $\tau = 1, \ldots, t$, knowing the past and current grants $g_1,
\ldots, g_t$, past and current prices $p_1, \ldots, p_t$, and all previous sales
$S_{uv}$, $u,v<t$. This is a \emph{disposition policy}.

\subsection{Simple policies}
We list some simple policies, already mentioned above.

\paragraph{Immediate liquidation (IL).}
We sell every share the moment it is granted. In other words, we set
$S_{tt} = g_t$ and $S_{t\tau} = 0$ for $\tau < t$. Ultimately,
we have $S = \diag(g)$.

\paragraph{Sell when long term (LT).}
We hold each share until it is one year old, and the reduced
tax rate applies. In particular, we set $S_{t,t-12} = g_{t-12}$
and $S_{t \tau} = 0$ for all other $\tau$.

\paragraph{Sell when long term or a loss (LTL).}
As an extension to the LT policy, we may choose
to also sell lots that are at a loss, \ie, $S_{t \tau} = g_\tau$ if
$p_t < p_\tau$.

\paragraph{Hold (H).}
We hold all the shares until the end of the horizon, which is when we sell all,
\ie, $S_{T \tau} = g_\tau$, and $S_{t \tau} = 0$ for $t < T$
and all $\tau$.

These policies are readily extended to handle constraints, by simply not selling 
when selling is not allowed, or not selling from specific lots, when the wash 
sale constraint is in force.
For example, LT would be modified to sell a lot the first time it is
long term and selling is allowed.

\subsection{Forecasts}\label{s:forecasts}
Unlike the simple policies described above, that only consider information
from the past and present, a more general policy can
take into account forecasts of the future. We denote by $g^{(t)}$ the
vector of past and present stock grants $g^{(t)}_1, \ldots, g^{(t)}_t$, and
future grants $g^{(t)}_{t+1}, \ldots, g^{(t)}_T$ forecasted at time $t$.
Similarly, the forecast of sales limits is denoted by $c^{(t)}$.
We denote the value of the IL strategy, forecasted at time $t$, by
\[
V^{(t)} = \sum_{i=1}^T \delta^{i-1} g^{(t)}_i p^{(t)}_i,
\]
where $p^{(t)}$ is the vector of past, present, and expected future prices,
as described in the following subsection.

\subsection{Stochastic price model}\label{s:price-model}
We use a standard stochastic model of the asset price as a geometric Brownian
motion~\cite{shreve1991brownian}, 
\[
\log p_{t+1}  = \log p_t + v_t, \quad t=1, \ldots, T-1,
\]
where $v_1, \ldots, v_{T-1}$ are independent with $v_t \sim \mathcal
N(\mu,\sigma^2)$. Here $12 \mu$ is the annualized (log) return of the stock, and
$\sqrt{12} \sigma$ is its annualized volatility. The mean and covariance of $p$,
conditioned on the information available at time $t$, are
\[
\textstyle\Expect_t (p) = p^{(t)}, \quad p^{(t)}_\tau =
\left\{
\begin{array}{ll}
p_\tau & \tau \leq t,\\
p_t \exp((\tau-t)(\mu + \sigma^2/2)) & \tau > t,
\end{array}
\right.
\]
and 
\[
\textstyle\cov_t (p) = \Sigma^{(t)}, \quad
\Sigma^{(t)}_{ij}  =
\left\{
\begin{array}{ll}
0 & \min\{i, j\} \leq t,\\
p^{(t)}_i p^{(t)}_j ( \exp((\min\{i, j\}-t)\sigma^2) - 1) & \min\{i, j\} > t.
\end{array}
\right.
\]

\paragraph{Conditional mean and variance of EP.}
The EP is linear in $p$. We expand it as
\[
E(S) = \sum_{t=1}^T \delta^{t-1} \left( (s_t - g_t) p_t
- \sum_{\tau=1}^t \rho(t-\tau) S_{t\tau} (p_t - p_\tau) \right).
\]
Isolating $p$ gives
\BEQ\label{e-ell-mat}
E(S) = a^T p, \quad a = D(s - g) - (D (R \circ S) - (R \circ S)^T D) \ones,
\EEQ
where $D$ is a diagonal matrix of size $T$ with $D_{tt} = \delta^{t-1}$ and
$R$ is a $T$ by $T$ matrix with $R_{t\tau} = \rho(t-\tau)$ for $t \geq \tau$
and $0$ otherwise. We denote by $\circ$ the elementwise or Hadamard product.

Using the conditional mean and covariance of the price vector $p$ from above,
the conditional mean and variance of the EP are
\[
\textstyle\Expect_t(E(S)) = a^T p^{(t)}, \quad
\textstyle\var_t(E(S)) = a^T \Sigma^{(t)} a.
\]

\section{Model predictive control policy}\label{s-mpc}
We propose a model predictive control (MPC) policy
\cite{rawlings2017model,kouvaritakis2016model,wang2009fast,garcia1989model},
also known as receding horizon control (RHC), or in this case,
shrinking horizon control, since we plan
over a horizon with a fixed terminal time $T$.

At each period $t$, the previous sales $S_{uv}$ for $u=1, \ldots, t-1$ and 
$v = 1,\ldots, u$ have already been chosen, and we are to choose 
$S_{t \tau}$ for $\tau =1, \ldots, t$, \ie, the $t$th row of the matrix $S$.
The current and past prices and grants are known.  The current sales limit is 
also known.
MPC forms a plan at time $t$, denoted by $Z_{uv}$ for $u=t,t+1, \ldots, T$ 
and $v = 1,\ldots, u$.  In terms of $S$, the plan consists of the rows not yet decided,
$t$ through $T$.
The plan uses forecasts of the unknown quantities such as future grants and sales limits.
Our objective is to maximize the risk-adjusted EP, \ie, its mean
minus a positive risk aversion parameter times the variance (both conditioned on time $t$,
as derived in \S\ref{s:price-model}).
We solve this planning problem, and then execute the sales as
$S_{t \tau} = Z_{t \tau}$, which is the current step in the plan.
This corresponds to the $t$th row of $Z$.

This results in the convex quadratic program (QP)
\BEQ\label{e:problem}
\begin{array}{ll}
\mbox{maximize} & \Expect_t(E(Z)) / V^{(t)} - \gamma \var_t(E(Z)) / (V^{(t)})^2 \\
\mbox{subject to}
& Z \geq 0, \quad Z ~\mbox{lower triangular}, \quad
Z_{uv} = 0 ~\mbox{for}~(u,v) \in \mathcal W,\\
& Z \ones = z, \quad Z^T\ones = g^{(t)}, \quad
z \leq c^{(t)},\\
& Z_{uv} = S_{uv}, \quad u=1,\ldots,t-1, \quad v=1,\ldots,u,
\quad
\end{array}
\EEQ where $Z \in \reals^{T \times T}$ and $z \in \reals^T$ are the variables.
In this formulation we keep all variables, but constrain the ones that
correspond to already made decisions to have their previously decided value.
(Presolve methods, available in some solvers, eliminate these fixed variables,
so this incurs no performance penalty; see, \eg, \cite{Cederberg2026}.) The
forecasts of grants $g^{(t)}$, sales limits $c^{(t)}$, and the IL value
$V^{(t)}$, are those from \S\ref{s:forecasts}.

In \S\ref{sec:implementation} we describe how \eqref{e:problem} can be specified
and solved using CVXPY \cite{diamond2016cvxpy,agrawal2019differentiable}.
Following the rules of disciplined parametrized programming (DPP)
\cite{agrawal2019differentiable}, the problem is quickly re-solved for changing
parameter values between time steps. On an Apple M1 Pro, it takes about 20
milliseconds to solve the problem with $T=48$, a four-year period, and about one
second to carry out one simulation of the MPC policy.

\section{Numerical experiments} \label{s-experiments}
In this section we give the results of numerical experiments for the 
MPC strategy, with risk aversion values 
$\gamma \in \{0.35, 0.5, 0.7, 1.0, 1.4, 2.0, 2.8, 4.0, 5.6\}$,
as well as the four simple strategies.
Altogether we give results for~13 policies.
In all experiments we report the normalized EP, $E / V^{(1)}$, where $V^{(1)}$
is the IL value forecasted at the start of the horizon, as in
\S\ref{s:forecasts}.

\subsection{Synthetic data}
We consider a horizon of four years, \ie, $T=48$ months.
We assume that the stock price starts at 100 USD and follows the model
described in \S\ref{s:price-model} with $10\%$ annualized mean log-return
and $30\%$ annualized volatility, \ie, $\mu = 0.1/12$ and $\sigma=0.3/\sqrt{12}$.
We take the discount factor as $\delta=1.01^{-1/12}$ and tax rates $\rho^\text{st}=0.4$
and $\rho^\text{lt}=0.2$.
There are 100 shares granted at the beginning of each of the first twelve quarters.

\subsubsection{Results without sales limits}
Our first set of simulations does not include any limits on the sales, other
than the wash sale limits. We simulate each policy for 1000 realizations of the
price process, and record the EP $E$. 

\begin{figure}
\centering
\includegraphics[width=0.7\columnwidth]{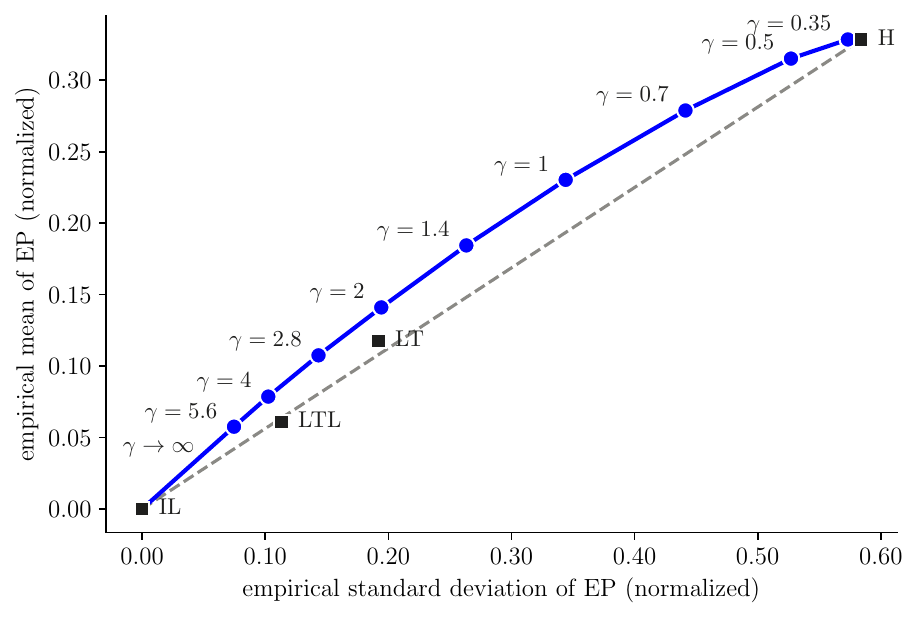}
\caption{Empirical mean and standard deviation of (normalized) EP.}
\label{fig:synthetic-pareto}
\end{figure}

Figure \ref{fig:synthetic-pareto} shows the mean and standard deviation over the
1000 simulations for the different policies. As expected, the IL and H
strategies form the minimum- and maximum-risk endpoints of the Pareto curve,
while the LT and LTL policies sit in between. The latter is Pareto-dominated by
the controller with $\gamma=4$, with an EP improvement of about two percentage
points, at lower risk, and by the controller with $\gamma=5.6$, with a risk
improvement of about four percentage points, at about the same EP. Similarly,
the $\gamma=2$ controller increases the EP by about two percentage points
compared to the LT policy, where both have a risk of about 19\%.

\begin{figure}
\centering
\includegraphics[width=\columnwidth]{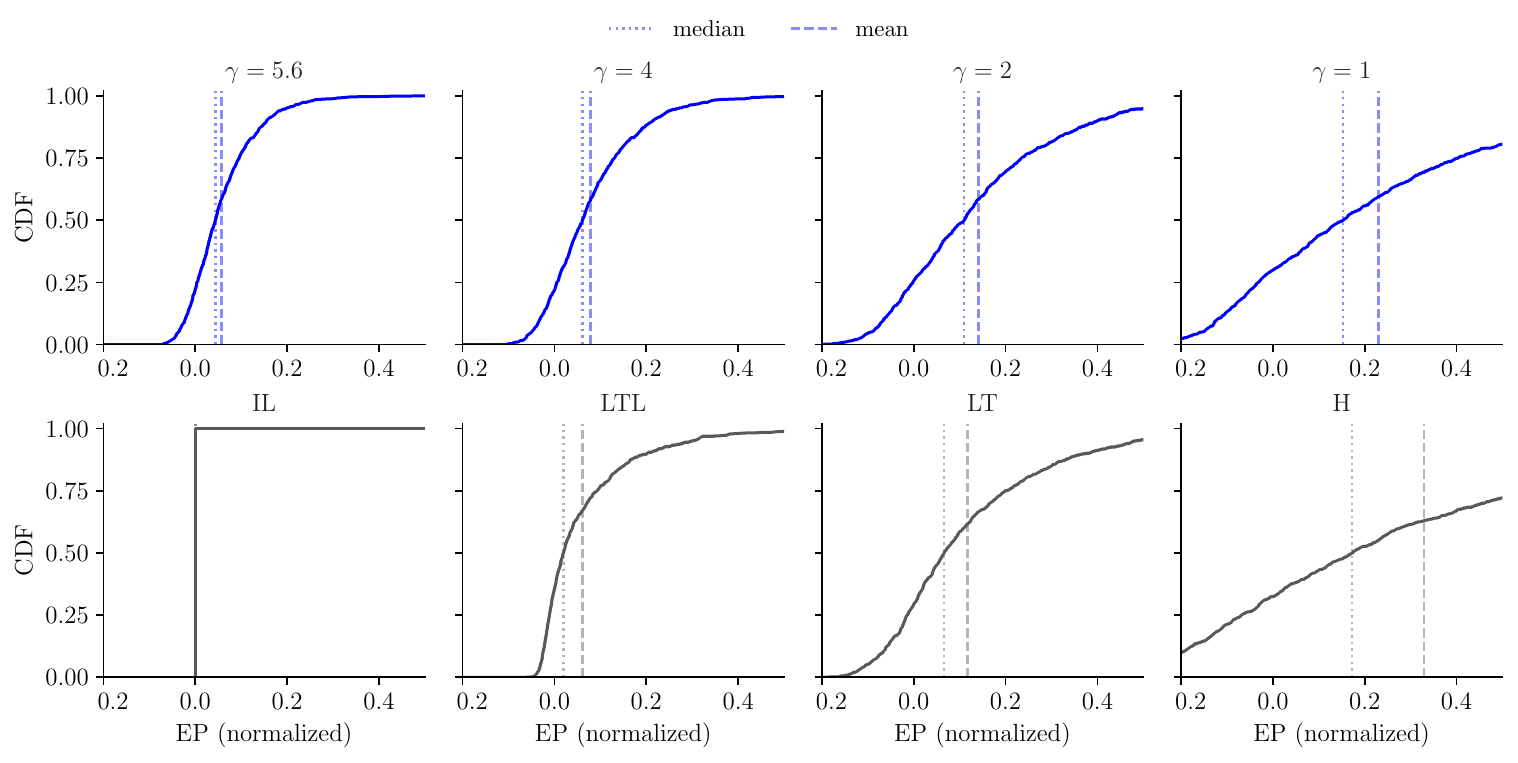}
\caption{Empirical cumulative distribution functions of (normalized) EP.}
\label{fig:synthetic-dist}
\end{figure}

Figure \ref{fig:synthetic-dist} shows the distributions for four values of
$\gamma$ in the top row, and for the four simple policies in the bottom row,
along with the respective median and mean. Table
\ref{tab:metrics-without-limits} lists the mean, median, tenth percentile, and
the empirical probability of a negative EP, for the eight policies. The latter
grows from 0.22 for $\gamma=5.6$ to 0.30 for $\gamma=1$, as the controller
becomes less risk-averse. Considering all four metrics, both the $\gamma=5.6$
and $\gamma=4$ controllers dominate the LTL policy. The $\gamma=2$ controller
dominates the LT policy.

\begin{table}
\begin{minipage}{\textwidth}
\centering
\begin{tabular}{lrrrr}
Policy & Mean & Median & 10th percentile & $\prob(E < 0)$ \\
\midrule
$\gamma = 5.6$ & $0.06$ & $0.04$ & $-0.02$ & $0.22$ \\
$\gamma = 4.0$ & $0.08$ & $0.06$ & $-0.03$ & $0.22$ \\
$\gamma = 2.0$ & $0.14$ & $0.11$ & $-0.07$ & $0.26$ \\
$\gamma = 1.0$ & $0.23$ & $0.15$ & $-0.12$ & $0.30$ \\\hline
IL & $0.00$ & $0.00$ & $0.00$ & $0.00$ \\
LTL & $0.06$ & $0.02$ & $-0.03$ & $0.35$ \\
LT & $0.12$ & $0.07$ & $-0.07$ & $0.29$ \\
H & $0.33$ & $0.17$ & $-0.20$ & $0.33$ \\
\bottomrule
\end{tabular}
\caption{Performance of controllers and simple policies.}
\label{tab:metrics-without-limits}
\end{minipage}
\end{table}

\begin{figure}
\centering
\includegraphics[width=\columnwidth]{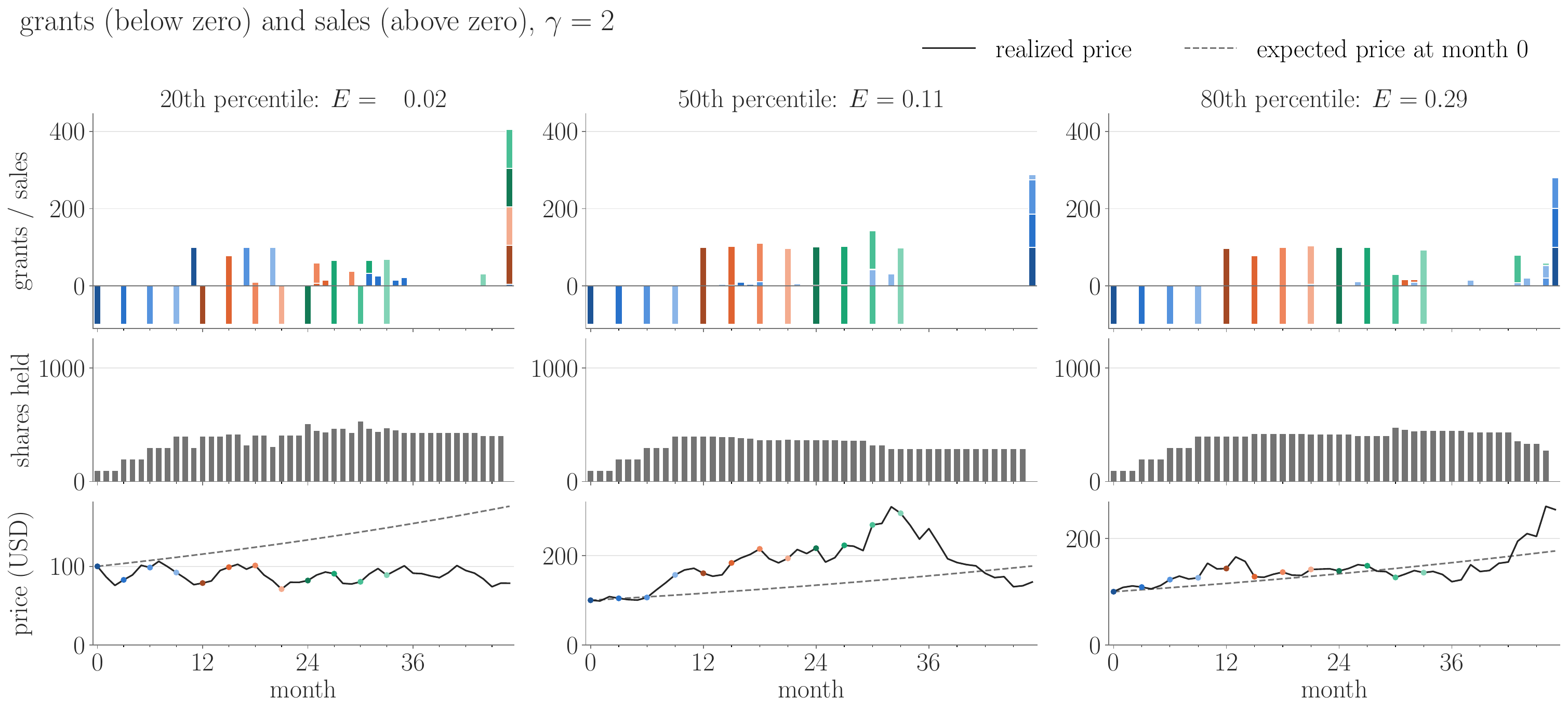}
\caption{Closed-loop sales for different price realizations.}
\label{fig:synthetic-schedules}
\end{figure}

For $\gamma=2$, figure \ref{fig:synthetic-schedules} shows the sales at the
20th, 50th, and 80th percentile, along with the respective number of shares held
over time, and the initially expected and realized price profiles, respectively.
In fact, the controller mixes the simple policies, in different ways. At the
50th percentile, some (portions) of the lots are sold immediately when granted,
and another part is held until the end of the horizon. At the 20th percentile,
shares from the first, third, and fourth quarter are sold just before they turn
long term, as they are held at a loss. A general phenomenon is that the number of
shares held plateaus as soon as about 400 shares are acquired, to control for
risk. To maintain this level, the choice of lots to sell from maximizes the
expected excess proceeds.

\subsubsection{Results with sales limits}
\begin{figure}
\centering
\includegraphics[width=0.7\columnwidth]{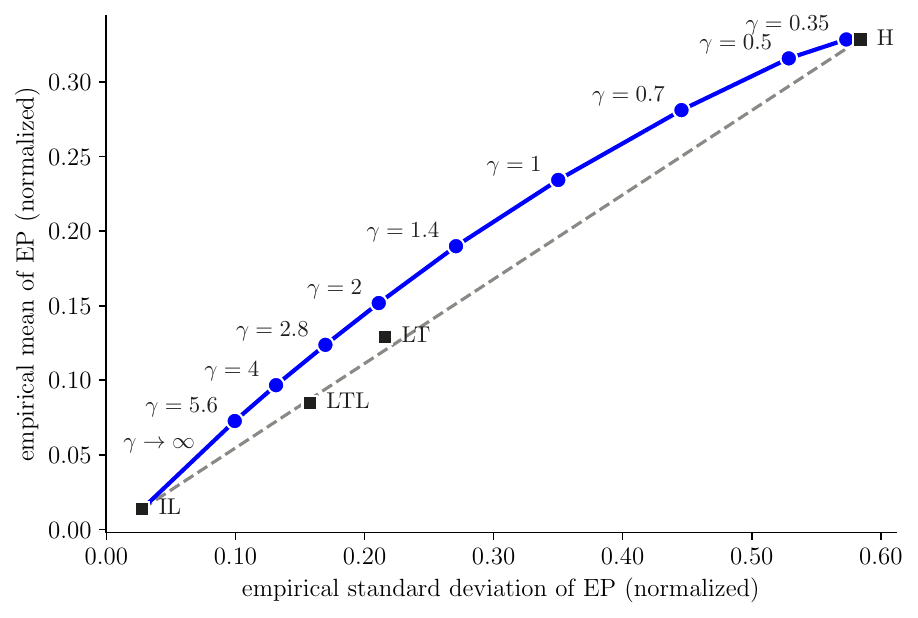}
\caption{Empirical mean and standard deviation of (normalized) EP, with blackouts.}
\label{fig:synthetic-pareto-blackout}
\end{figure}

\begin{figure}
\centering
\includegraphics[width=\columnwidth]{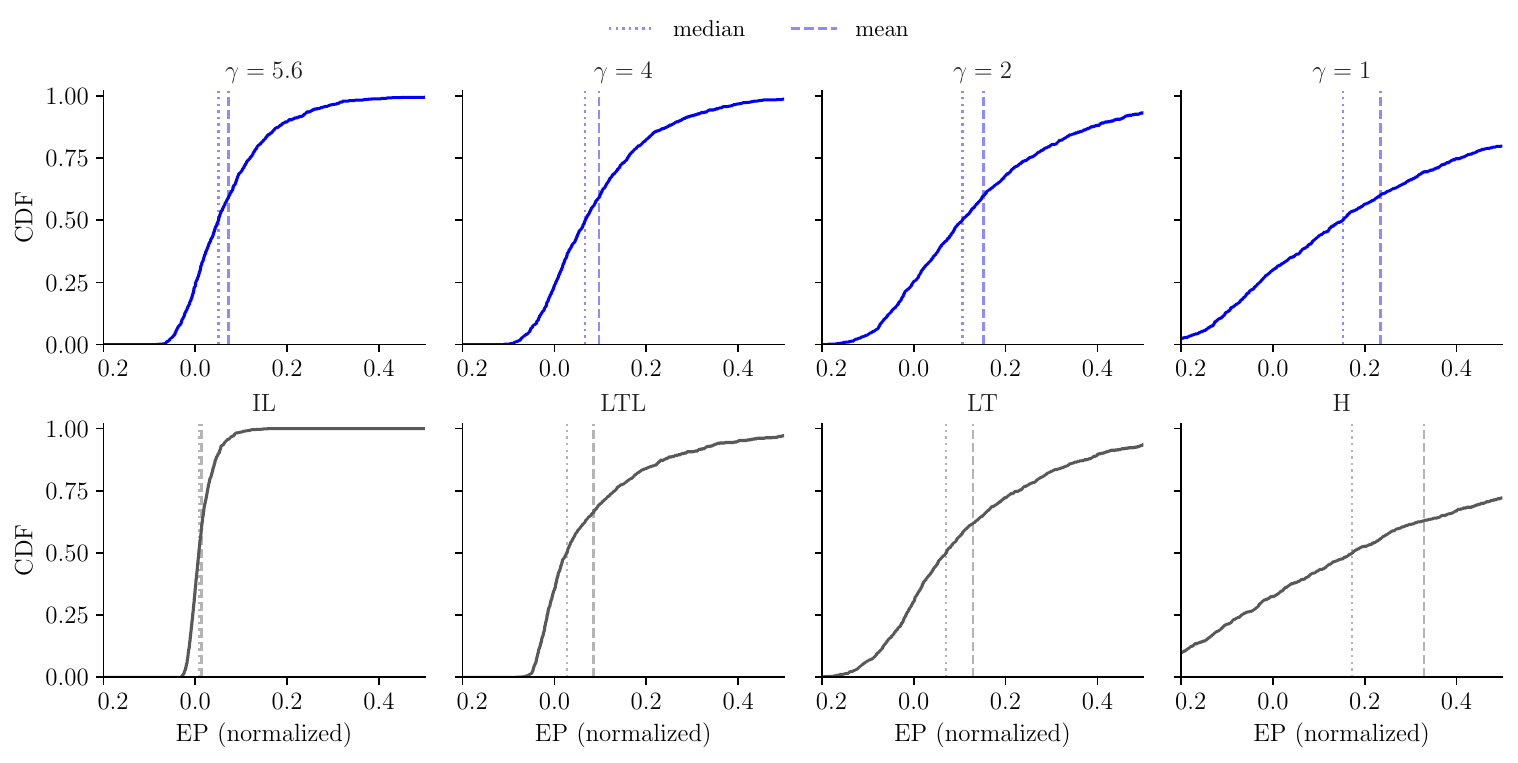}
\caption{Empirical cumulative distribution functions of (normalized) EP, with blackouts.}
\label{fig:synthetic-dist-blackout}
\end{figure}

When shares cannot be sold in the month of granting and the month after (called
a \emph{blackout}), the trade-off between expected EP and its risk looks mostly
similar to before, as shown in figure \ref{fig:synthetic-pareto-blackout}. The IL
and H policies are the extreme points on the Pareto frontier, and the LTL and LT
policies are dominated by the $\gamma=4$ and $\gamma=2$ controllers,
respectively. Also the distributions of EP look similar to before, as shown in
figure \ref{fig:synthetic-dist-blackout}. However, the IL policy now has a
strictly positive risk (and a strictly positive expected EP, since the stock
price is expected to increase).

Table \ref{tab:metrics-with-limits} shows that with the blackouts, all four
controllers have a smaller (or equal) risk of negative EP than all of the simple policies.
\begin{table}
\begin{minipage}{\textwidth}
\centering
\begin{tabular}{lrrrr}
Policy & Mean & Median & 10th percentile & $\prob(E < 0)$ \\
\midrule
$\gamma = 5.6$ & $0.07$ & $0.05$ & $-0.03$ & $0.23$ \\
$\gamma = 4.0$ & $0.10$ & $0.07$ & $-0.04$ & $0.24$ \\
$\gamma = 2.0$ & $0.15$ & $0.11$ & $-0.07$ & $0.25$ \\
$\gamma = 1.0$ & $0.23$ & $0.15$ & $-0.12$ & $0.30$ \\\hline
IL & $0.01$ & $0.01$ & $-0.01$ & $0.35$ \\
LTL & $0.08$ & $0.03$ & $-0.04$ & $0.35$ \\
LT & $0.13$ & $0.07$ & $-0.08$ & $0.30$ \\
H & $0.33$ & $0.17$ & $-0.20$ & $0.33$ \\
\bottomrule
\end{tabular}
\caption{Performance of controllers and simple policies, with blackouts.}
\label{tab:metrics-with-limits}
\end{minipage}
\end{table}

\begin{figure}
\centering
\includegraphics[width=\columnwidth]{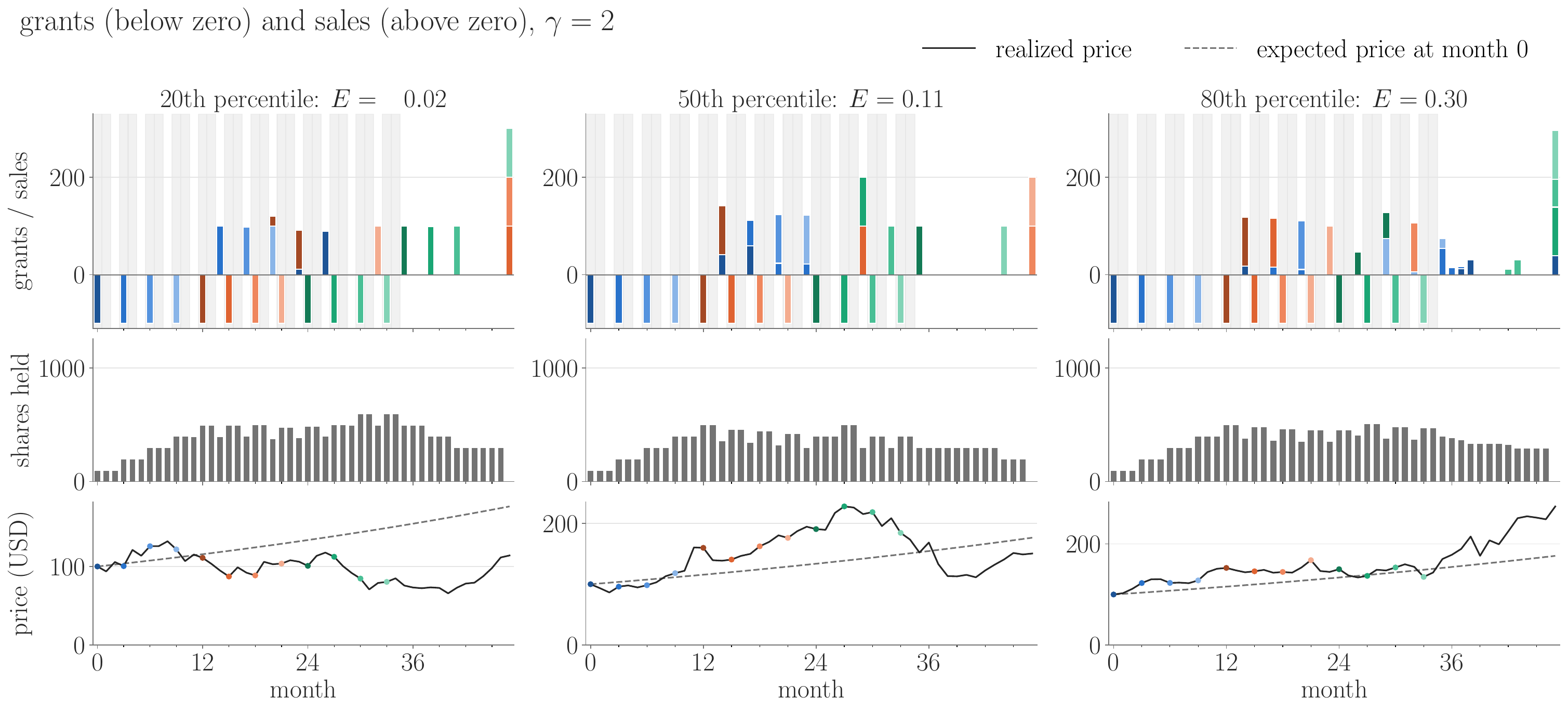}
\caption{Closed-loop sales for different price realizations, with blackouts.}
\label{fig:synthetic-schedules-blackout}
\end{figure}

Figure \ref{fig:synthetic-schedules-blackout} shows the 20th, 50th, and 80th
percentiles with the blackout windows as gray shading. Compared to without
blackouts, for the 50th percentile, we do not observe that the shares granted in
the second and third year are sold immediately. In fact, only shares from three
of those eight grants are sold two months after, when the respective
blackouts end. Still, for the 20th percentile, we observe the effect that stocks
held at a loss are sold just before they turn long term (now those granted in
the second, third, and fourth quarter). We also continue to observe that the
number of shares held plateaus, where it is now more difficult to maintain a
steady level, due to the blackouts.

\subsection{Real data}
We also evaluate the policies on historical prices. We use three large
technology companies that compensate employees with stock: Apple, Microsoft,
and Cisco Systems. The data are daily closing prices, adjusted for splits and
dividends, from January 2005 to September 2026. We take $p_t$ to be the last
closing price in month $t$. We slide a 48-month window forward three months at
a time, which gives 72 windows for each stock. (The windows overlap, so they
are not independent.) On each window we run the MPC policies and the four
simple policies. The grants, tax rates, cost of capital, and blackouts are the
same as in the synthetic experiments.

The MPC policy requires the parameters $\mu$ and $\sigma$ of the price model. We
take $\mu = 0.1/12$ for all three stocks, as in the synthetic experiments. We
re-estimate $\sigma$ each month as an exponentially weighted moving average of
the squared daily log returns, with a half-life of three months.

\begin{figure}
\centering
\includegraphics[width=\columnwidth]{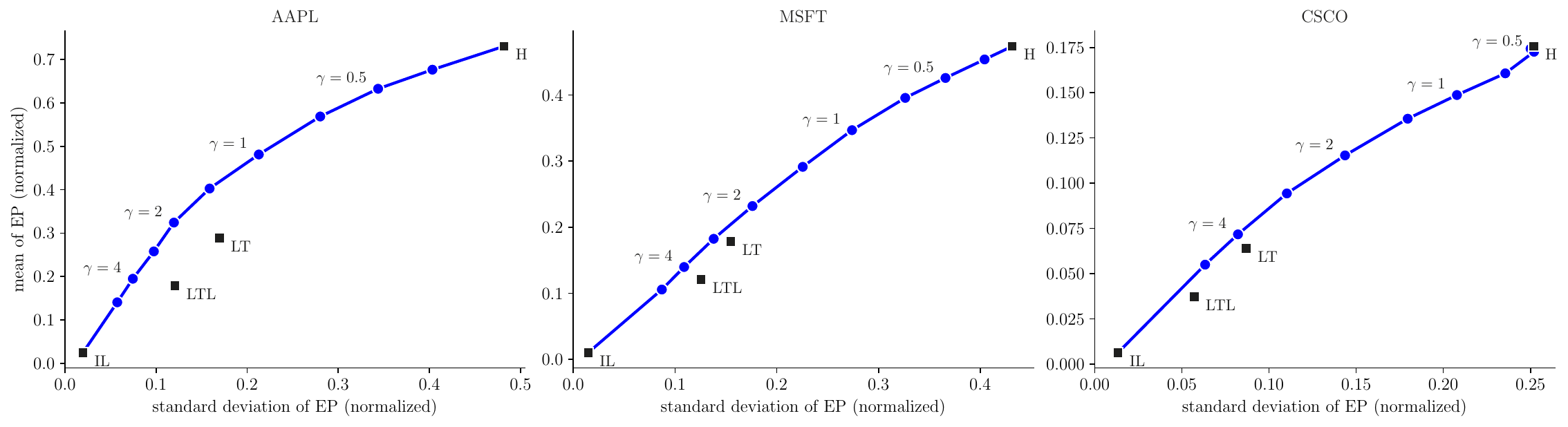}
\caption{Empirical mean and standard deviation of (normalized) EP over the
windows, with blackouts, for Apple, Microsoft, and Cisco.}
\label{fig:real-pareto}
\end{figure}

Figure \ref{fig:real-pareto} shows the mean and standard deviation of the EP
over the windows, for each stock. The three stocks behaved very differently
over this period, but in each case LT and LTL lie below the MPC trade-off
curve.

\section{Conclusions}
\label{s-conclusions}
We have proposed an MPC policy for tax-aware disposition that repeatedly solves
a convex optimization problem. Unlike simple policies that are fixed rules, the
MPC policy takes into account the individual's tolerance for risk and what she
believes about the future of the stock. Varying the risk aversion gives a family
of policies that range between immediate liquidation and hold, and can improve
on the simple policies.

We mention one practical point. The MPC policy maps the observed prices to
sales, so it could in principle be specified in advance as part of a Rule 10b5-1
trading plan. Sales made under such a plan are typically allowed in periods when
selling would otherwise be prohibited, which would relax the limits on sales.

\section*{Acknowledgments}
The authors thank Henrique Dubugras, Vinicius Esposito, Paul Sherman, Richard Schäli,
and their team at Sharpe for insightful suggestions.

\appendix

\section{Implementation}\label{sec:implementation}
The code in figure \ref{f-mv} specifies and solves problem
\eqref{e:problem} with CVXPY. In lines 5 and 6, the auxiliary variables
\texttt{a} (from equation \eqref{e-ell-mat}) and \texttt{y} are declared.
Line 22 sets \texttt{y == F\_t @ a} where \texttt{F\_t} is a factor of the covariance
matrix $\Sigma^{(t)}$, normalized by $V^{(t)}$. The parameter \texttt{p\_t}
takes normalized values, too.
The parameters \texttt{W} and \texttt{past} are masks with entries equal to 0 or 1.
These modeling choices make the problem formulation follow the rules of
disciplined parametrized programming (DPP) \cite{agrawal2019differentiable},
such that the problem is quickly re-solved for changing parameter values.
(On an Apple M1 Pro, it takes about 20 milliseconds to solve the problem for $T=48$.)

\begin{figure}
\lstset{language=mypython,
numbers=left,
xleftmargin=0.1\columnwidth,
linewidth=0.9\columnwidth}
\begin{lstlisting}[language=mypython]
import cvxpy as cp

Z = cp.Variable((T, T), nonneg=True)
z = cp.sum(Z, axis=1)
a = cp.Variable(T)
y = cp.Variable(T)

p_t = cp.Parameter(T)
gamma = cp.Parameter(nonneg=True)
F_t = cp.Parameter((T, T))
g_t = cp.Parameter(T)
c_t = cp.Parameter(T)
past = cp.Parameter((T, T))
S = cp.Parameter((T, T))
W = cp.Parameter((T, T))

RZ = cp.multiply(R, Z)
problem = cp.Problem(
  cp.Maximize(a @ p_t - gamma * cp.sum_squares(y)),
  [
    a == D @ (z - g_t) - cp.sum(D @ RZ - RZ.T @ D, axis=1),
    y == F_t @ a,
    cp.upper_tri(Z) == 0,
    cp.multiply(W, Z) == 0,
    cp.sum(Z, axis=0) == g_t,
    z <= c_t,
    cp.multiply(past, Z) == S
  ]
)
p_t.value, ... = ...
problem.solve()
sales = Z.value[t]
\end{lstlisting}
\caption{Disposition planning with CVXPY. All dimensions and data are given.}
\label{f-mv}
\end{figure}

\clearpage
\bibliography{refs}

\end{document}

%% file: defs.tex
\newcommand{\BEAS}{\begin{eqnarray*}}
\newcommand{\EEAS}{\end{eqnarray*}}
\newcommand{\BEA}{\begin{eqnarray}}
\newcommand{\EEA}{\end{eqnarray}}
\newcommand{\BEQ}{\begin{equation}}
\newcommand{\EEQ}{\end{equation}}
\newcommand{\BIT}{\begin{itemize}}
\newcommand{\EIT}{\end{itemize}}
\newcommand{\BNUM}{\begin{enumerate}}
\newcommand{\ENUM}{\end{enumerate}}

\newcommand{\BA}{\begin{array}}
\newcommand{\EA}{\end{array}}

\newcommand{\eg}{{\it e.g.}}
\newcommand{\ie}{{\it i.e.}}

\newcommand{\ones}{\mathbf 1}

\newcommand{\reals}{{\mbox{\bf R}}}

\newcommand{\diag}{\mathop{\bf diag}}

\newcommand{\Expect}{\mathop{\bf E{}}}

\newcommand{\var}{\mathop{\bf var}}
\newcommand{\cov}{\mathop{\bf cov}}

{\begin{quote}}{\end{quote}}

\makeatletter
\long\def\@makecaption#1#2{
\vskip 9pt
\begin{small}
\setbox\@tempboxa\hbox{{\bf #1:} #2}
\ifdim \wd\@tempboxa > 5.5in
\begin{center}
\begin{minipage}[t]{5.5in}
\addtolength{\baselineskip}{-0.95pt}
{\bf #1:} #2 \par
\addtolength{\baselineskip}{0.95pt}
\end{minipage}
\end{center}
\else
\hbox to\hsize{\hfil\box\@tempboxa\hfil}
\fi
\end{small}\par
}
\makeatother

\newcounter{oursection}

\newcounter{lecture}

\newcommand{\prob}{\mathbf{prob}}